\documentclass[12pt,reqno]{amsart}
\usepackage[skip=5pt plus1pt, indent=20pt]{parskip}

\usepackage{mathpazo}
\usepackage{amsmath,amssymb,amsxtra,color,calligra,mathrsfs,tcolorbox}

\usepackage{enumerate}

\usepackage{needspace}

\usepackage[us,12hr]{datetime}

\usepackage{xcolor} 
\colorlet{mdtRed}{red!50!black}
\colorlet{dblue}{blue!50!black}
\usepackage[colorlinks,pagebackref=true]{hyperref}
\hypersetup{linkcolor=dblue,citecolor=dblue,filecolor=dullmagenta,urlcolor=mdtRed}
\renewcommand*{\backref}[1]{}
\renewcommand*{\backrefalt}[4]{[{%
		\ifcase #1 Not cited.%
		\or $\uparrow$~#2.%
		\else $\uparrow$~#2.%
		\fi%
	}]}
\usepackage[all]{xy}
\usepackage{tikz,tikz-cd,tkz-graph,enumerate}
\usetikzlibrary{matrix,arrows,decorations.pathmorphing}

\usepackage[us,12hr]{datetime}
\usepackage{comment}

\newcommand{\mc}[1]{\mathcal{#1}}

\newcommand{\bb}[1]{\mathbb{#1}}

\newcommand{\op}[1]{\operatorname{#1}}

\newcommand{\doi}[1]{\href{https://doi.org/#1}{doi:#1}}

\DeclareMathOperator{\sEnd}{\mathcal{E}\!\textit{nd}}

\DeclareMathOperator{\Coh}{\mathcal{C}\textit{oh}}
\DeclareMathOperator{\Vect}{\mathcal{V}\textit{ect}}

\DeclareMathOperator{\LSys}{\mathsf{LSys}}

\numberwithin{equation}{subsection}

\newtheorem{theorem}{Theorem}[section]
\newtheorem{proposition}[theorem]{Proposition}
\newtheorem{lemma}[theorem]{Lemma}
\newtheorem{corollary}[theorem]{Corollary}

\theoremstyle{definition}
\newtheorem{definition}[theorem]{Definition}

\theoremstyle{remark}
\newtheorem{remark}[theorem]{Remark}

\newcommand{\NF}{\operatorname{NF}}
\newcommand{\Higgs}{\mathcal{H}\textit{iggs}}

\newcommand{\Spec}{\operatorname{Spec}}

\newcommand{\Pic}{\operatorname{Pic}}

\newcommand{\rk}{\operatorname{rk}}
\newcommand{\ch}{\operatorname{ch}}
\newcommand{\OO}{\mathcal O}
\newcommand{\CC}{\mathbb C}

\newcommand{\ps}{\pi_1^S}

\newcommand{\git}{\mathbin{/\mkern-6mu/}}
\newcommand{\rpb}{r^{\natural}}

\DeclareMathOperator{\Aut}{Aut}

\BeforeBeginEnvironment{theorem}{\Needspace{6\baselineskip}}
\BeforeBeginEnvironment{proposition}{\Needspace{5\baselineskip}}
\BeforeBeginEnvironment{corollary}{\Needspace{5\baselineskip}}
\BeforeBeginEnvironment{lemma}{\Needspace{5\baselineskip}}

\title[On Numerically Flat Bundles on GIT Quotients]{On Numerically Flat Bundles on GIT Quotients}

\author{Arjun Paul}

\address{Department of Mathematics and Statistics, Indian Institute of Science Education and Research Kolkata, India}

\email{arjun.paul@iiserkol.ac.in}

\subjclass[2020]{14L24, 14F35, 14D20, 14J60, 14L15}

\keywords{Numerically flat bundle, S-fundamental group scheme, geometric invariant theory, moduli of principal bundles, klt singularity}

\thanks{Corresponding author: Arjun Paul}

\thanks{Last updated on \today\ at \currenttime\ (IST)}

\begin{document}

\begin{abstract}
	Let $k$ be an algebraically closed field. 
	Let $G$ be a connected reductive affine algebraic group over $k$ acting on a connected smooth projective $k$--variety $X$, and let $X\git{G}$ be the GIT quotient of $X$ with respect to a $G$--linearized ample line bundle whose semistable locus is non-empty. 
	In arbitrary characteristic, we construct a fully faithful exact tensor functor from the category of numerically flat vector bundles on $X\git{G}$ to that on $X$, and show that the induced homomorphism of $S$--fundamental group-schemes is faithfully flat. 
	When $\op{Char}(k) = 0$, we show that this functor is an equivalence of categories, and hence the $S$--fundamental group-schemes of $X$ and $X\git{G}$ are isomorphic. 
	As an application, we determine the $S$--fundamental group-schemes of the moduli spaces of semistable principal $G$--bundles on a smooth complex projective curve of genus at least $2$. 
\end{abstract}

\maketitle


\section{Introduction}

\subsection{Background and motivation}
Let $k$ be an algebraically closed field, and let $T$ be a connected reduced proper $k$--scheme. A vector bundle $E$ on $T$ is said to be {\it numerically flat} if both $E$ and its dual $E^\vee$ are nef; this notion goes back to \cite{DPS}. Let $\NF(T)$ be the category of numerically flat vector bundles on $T$. Given a closed point $t \in T(k)$, the category $\NF(T)$ together with the fiber functor $E \mapsto E_t$ is a neutral Tannakian category. Then by \cite{DM} it is equivalent to the category of finite-dimensional representations of an affine $k$--group-scheme $\pi_1^S(T, t)$, known as the {\it $S$--fundamental group-scheme of $T$}. It was introduced for curves by Biswas, Parameswaran and Subramanian in \cite{BPS}, and was defined and studied in general by Langer in \cite{Lan1, Lan2}. The \'etale fundamental group of $T$ is a quotient of $\pi_1^S(T, t)$. However, $\pi_1^S(T, t)$ contains more information, because it also sees non-torsion numerically trivial line bundles and unipotent vector bundles on $T$. 

It is an interesting problem to determine how the $S$--fundamental group-scheme behaves under natural geometric constructions. It is known that $\pi_1^S$ is a birational invariant of smooth projective varieties (see \cite[Lemma 8.3]{Lan1}, \cite{HM} and \cite{LW}), and that it is compatible with products \cite[Theorem 4.1]{Lan2}. The $S$--fundamental group-schemes of the symmetric products of a smooth projective curve in characteristic $p > 0$, and of the Hilbert schemes of points on a smooth projective surface in characteristic $p > 3$, are determined in \cite{PScurve} and \cite{PShilb}, respectively. In this article, we study this problem for quotients arising from geometric invariant theory. 

Let $X$ be a connected smooth projective variety over $k$. Let $G$ be a connected reductive affine algebraic group over $k$ acting on $X$, and let $L$ be a $G$--linearized ample line bundle on $X$. Assume that $U := X^{ss}(L) \ne \emptyset$, and let 
\begin{equation}\label{eqn:Quotient-map-for-GIT-quotient-intro}
	q : U \longrightarrow Q := X\git_LG 
\end{equation}
be the associated quotient map. Note that $Q$ is a normal projective variety, and $q$ defines a rational map $r : X \dashrightarrow Q$. In general, $Q$ is singular and its dimension is smaller than that of $X$; moreover, the action of $G$ on $U$ need not be free, and there could be strictly semistable points. Nevertheless, some of the fundamental invariants of $X$ survive in the quotient. In \cite{BHP} Biswas, Hogadi and Parameswaran proved that $r$ induces an isomorphism between the \'etale fundamental groups of $X$ and $Q$, and also between their topological fundamental groups when $k = \bb C$. This naturally leads one to ask whether the same holds for the $S$--fundamental group-schemes. 

Since $r$ is not a morphism in general, it is not clear a priori how to pull back a numerically flat vector bundle from $Q$ to $X$. Indeed, given $E \in \NF(Q)$, its pullback along $r$ is defined only over the domain of definition of $r$, and one needs to extend it to a numerically flat vector bundle on the whole of $X$. The aim of this article is to construct such an extension functorially in arbitrary characteristic, and to show that every numerically flat vector bundle on $X$ arises in this way if $\op{Char}(k) = 0$. 

\subsection{Main results}
Let $r : X \dashrightarrow Y$ be any rational map of projective $k$--varieties with $X$ smooth, and let $Z$ be the normalization of the closure of the graph of $r$ with the projection morphisms $p : Z \to X$ and $f : Z \to Y$. In Theorem~\ref{thm:rational-pullback} we show that 
\begin{equation*}
	r^\natural := p_*f^* : \NF(Y) \longrightarrow \NF(X) 
\end{equation*}
is an exact tensor functor, which agrees with the usual pullback over the domain of definition of $r$, and is independent of the choice of a normal projective model resolving $r$. We call it the {\it rational pullback} along $r$. For the GIT quotient we prove the following. 

\begin{theorem}[see Theorem~\ref{thm:algebraic-intro}]\label{thm:algebraicintro}
	Let $k$ be an algebraically closed field of arbitrary characteristic. Let $X$, $G$, $L$, $U$ and $Q$ be as above, and let $r : X \dashrightarrow Q$ be the rational map defined by $q$. 
	\begin{enumerate}[(i)]
		\item The rational pullback $r^\natural : \NF(Q) \longrightarrow \NF(X)$ is a fully faithful exact tensor functor, whose image is closed under subobjects and quotients. 
		
		\item For any $x \in U(k)$, the homomorphism $r_*^S : \pi_1^S(X, x) \longrightarrow \pi_1^S(Q, q(x))$ induced by $r^\natural$ is faithfully flat. 
		
		\item If $\op{Char}(k) > 0$, then $r^\natural$ commutes with the Frobenius pullbacks. 
	\end{enumerate}
\end{theorem}

In particular, $r^\natural$ is injective on the set of isomorphism classes of numerically trivial line bundles, and it induces injective homomorphisms between the first cohomology groups of numerically flat vector bundles; see Corollary~\ref{cor:allchar}. In characteristic zero we have the following stronger result. 

\begin{theorem}[see Theorem~\ref{thm:char-zero-comparison} and Proposition~\ref{prop:charzero}]\label{thm:main}
	With the above notation, assume that $\op{Char}(k) = 0$. 
	\begin{enumerate}[(i)]
		\item The rational pullback $r^{\natural} : \NF(Q) \longrightarrow \NF(X)$ is an exact tensor equivalence, whose restriction to $U$ agrees with the pullback $q^*$. 
		
		\item Let $Z$ be a smooth projective variety with a projective birational morphism $p : Z \to X$ that is an isomorphism over $U$. If $r\circ p$ extends to a morphism $f : Z \to Q$, then 
		\begin{equation*}
			r^{\natural} = p_*f^* \quad \text{ and } \quad (r^{\natural})^{-1} = f_*p^*. 
		\end{equation*}
		
		\item For any $x \in U(k)$, the homomorphism $r_*^S : \pi_1^S(X, x) \longrightarrow \pi_1^S(Q, q(x))$ induced by $r^\natural$ is an isomorphism of affine $k$--group-schemes. 
	\end{enumerate}
\end{theorem}

Thus, if $\op{Char}(k) = 0$, for every numerically flat vector bundle $E$ on $X$ there is a unique numerically flat vector bundle $F$ on $Q$, up to isomorphism, such that $E \cong r^\natural F$. In particular, $E\big\vert_U \cong q^*F$ descends to $Q$, and it carries a distinguished $G$--linearization for which all the stabilizers act trivially on the fibers; see Corollary~\ref{cor:descent}. Theorem~\ref{thm:main} also holds over a field of characteristic zero which is not algebraically closed, if numerical flatness is understood geometrically; see Corollary~\ref{cor:nonclosed}. 

In positive characteristic, we do not know whether $r^\natural$ is essentially surjective in general, or equivalently, whether the faithfully flat homomorphism $r_*^S$ is an isomorphism. Note that this does not follow from the isomorphism of \'etale fundamental groups in \cite{BHP}. 

The key ingredient for Theorem~\ref{thm:main} is a comparison principle (see Theorem~\ref{thm:principle}), which says that if a surjective morphism of complex projective varieties of klt type induces an isomorphism of their topological fundamental groups, then it also induces an isomorphism of their $S$--fundamental group-schemes. This can be applied to varieties other than GIT quotients of smooth projective varieties. As an application, we obtain the following result on moduli of principal bundles. 

\begin{theorem}[see Theorem~\ref{thm:principal-bundles}]\label{thm:principal-bundles-intro}
	Let $C$ be a connected smooth complex projective curve of genus $g \geq 2$. Let $G$ be a connected reductive affine algebraic group over $\bb C$, and let $A = G/[G, G]$. Fix $\delta \in \pi_1(G)$ with image $\bar\delta \in \pi_1(A)$. Let $M_G^\delta(C)$ be the moduli space of semistable principal $G$--bundles on $C$ of topological type $\delta$, and let $J_A^{\bar\delta}(C)$ be the moduli space of principal $A$--bundles on $C$ of topological type $\bar\delta$. Then the morphism 
	\begin{equation*}
		\varphi : M_G^\delta(C) \longrightarrow J_A^{\bar\delta}(C) 
	\end{equation*}
	given by extension of structure group induces an isomorphism of the $S$--fundamental group-schemes $\varphi_*^S : \pi_1^S(M_G^\delta(C), [E]) \longrightarrow \pi_1^S(J_A^{\bar\delta}(C), \varphi([E]))$, for every closed point $[E] \in M_G^\delta(C)$. 
\end{theorem}

Since $J_A^{\bar\delta}(C)$ is isomorphic to a product of copies of $\Pic^0(C)$, it follows from \cite[Theorem 6.1]{Lan2} that $\pi_1^S(M_G^\delta(C), [E])$ is commutative. If $G$ is semisimple, then $J_A^{\bar\delta}(C)$ is a point, and hence every numerically flat vector bundle on $M_G^\delta(C)$ is trivial. For $G = \op{GL}_n(\bb C)$, the morphism $\varphi$ is the determinant morphism from the moduli space of semistable vector bundles of rank $n$ and degree $d$ on $C$ to $\Pic^d(C)$; see Corollary~\ref{cor:curve-bundle-moduli}.

\subsection{Organization}
We briefly describe the organization of this paper. In \S\,\ref{sec:prelim} we work in arbitrary characteristic. We recall numerically flat vector bundles, prove descent of subobjects along proper morphisms and birational descent, construct the rational pullback functor, and prove Theorem~\ref{thm:algebraicintro}. In \S\,\ref{sec:complex} we work in characteristic zero. We prove the comparison principle for complex projective varieties of klt type in \S\,\ref{sec:principle}, and then use it to prove Theorem~\ref{thm:main} over $\bb C$ in \S\,\ref{sec:git}. The case of an arbitrary ground field of characteristic zero is treated after that. In \S\,\ref{sec:application} we discuss the application to moduli spaces of principal bundles on curves, and prove Theorem~\ref{thm:principal-bundles-intro}.


\section{Numerically flat bundles and rational pullback}\label{sec:prelim}

Unless otherwise specified, $k$ denotes an algebraically closed field. A $k$--variety is an integral separated scheme of finite type over $k$. A vector bundle on a scheme $T$ is a locally free coherent sheaf of finite rank. 
For a vector bundle $E$ on a $k$--variety $T$, we denote by $\bb P(E)$ the total space of the projective bundle of $E$ over $T$.

\subsection{Numerical flatness and proper descent}

\begin{definition}
	Let $T$ be a connected reduced proper $k$--scheme. 
	A vector bundle $E$ on $T$ is said to be 
	\begin{enumerate}
		\item \emph{numerically effective (nef)} if the line bundle $\mc O_{\bb P(E)}(1)$ is nef. 
		
		\item \emph{numerically flat} if both $E$ and $E^\vee$ are nef. 
	\end{enumerate}
\end{definition}

Let $\Coh(T)$ be the category of coherent sheaves on $T$. 
Let $\NF(T)$ be the full subcategory of $\Coh(T)$ consisting of numerically flat vector bundles on $T$. 
Let $\Vect_k$ be the category of finite-dimensional $k$--vector spaces. 
Given a closed point $t \in T(k)$, the fiber functor $\mc F_t : \NF(T) \to \Vect_k$ given by sending $E \in \NF(T)$ to its fiber $E_t \in \Vect_k$ makes $(\NF(T), \mc F_t)$ a neutral Tannakian category, and then by \cite{DM} the functor  $\underline{\Aut}^{\otimes}(\mc F_t)$ is represented by an affine group-scheme $\pi_1^S(T,t)$ known as the {\it $S$--fundamental group-scheme of $T$}; see \cite{Lan1,Lan2}.

\begin{lemma}[{\cite[\S\,1.2]{Lan1}; see also \cite[Theorem 6.2.12]{Lazarsfeld-book-II} over $\bb C$}]
\label{lem:nef}
	Let $f : S \to T$ be a morphism of projective $k$--varieties and $E$ is a vector bundle on $T$. 
	If $E$ is nef, then $f^*E$ is nef. Converse holds if $f$ is proper and surjective. 
\end{lemma}

\begin{lemma}
	\label{lem:ff}
	If $f : S \to T$ is proper and $f_*\mc O_S = \mc O_T$, then the pullback functor $f^* : \Vect(T) \to \Vect(S)$ is fully faithful. 
\end{lemma}

\begin{proof}
	Follows from the projection formula \cite{Hart}. 
\end{proof}

\begin{lemma}[Subobjects of the unit]\label{lem:unit}
	Let $T$ be a connected reduced projective $k$-scheme. Every subobject or quotient of $\OO_T^{\oplus r}$ in $\NF(T)$ is trivial, and every inclusion between trivial objects is given by a constant matrix.
\end{lemma}

\begin{proof}
	Since $\NF(T)$ is a neutral Tannakian category by \cite[Proposition 5.5 and \S\,6]{Lan1}, a subrepresentation or quotient of a trivial representation is trivial. Since  $H^0(T,\mc O_T) = k$, the last assertion follows. 
\end{proof}

\begin{proposition}[Subobject descent without flatness]\label{prop:properff}
	Let $f : S \to T$ be a surjective projective morphism of 
	projective $k$--varieties with $f_*\mc O_S = \mc O_T$. 
	Then $f^* : \NF(T) \to \NF(S)$ is fully faithful 
	and its image is closed under subobjects and quotients. 
	In particular, for any $s_0 \in S(k)$ with $t_0 = f(s_0)$ 
	the homomorphism of $S$-fundamental group schemes 
	$$\widetilde{f} : \pi_1^S(S, s_0) \to \pi_1^S(T, t_0)$$ 
	induced by $f^*$ is faithfully flat. 
\end{proposition}

\begin{proof}
	Note that $f^*$ is fully faithful by Lemma \ref{lem:nef} and \ref{lem:ff}. Given $E \in \NF(T)$, let 
	\begin{equation}\label{eqn:sub-quot-obj-ext-seq}
		0 \to A \to f^*E \to B \to 0
	\end{equation}
	be an exact sequence in $\NF(S)$. Let $\rk(A) = d$. 
	Then the subbundle $A \subseteq f^*E$ determines a $T$--morphism 
	\begin{equation*}
		\phi : S \to \op{Gr}_T(d, E)
	\end{equation*}
	to the relative Grassmannian $\op{Gr}_T(d, E) \stackrel{q}{\to} T$ of rank $d$ subbundles of $E$. 
	Since $f_*\mc O_S = \mc O_T$, the fibers of $f$ are geometrically connected by Stein factorization theorem  \cite[\href{https://stacks.math.columbia.edu/tag/03H2}{Tag 03H2}]{Stacks}. 
	Given a closed point $t_0 \in T(k)$, restricting the exact sequence \eqref{eqn:sub-quot-obj-ext-seq} to the reduced fiber $(S_{t_0})_{\rm red}$ and applying Lemma \ref{lem:unit} we see that the classifying map $\phi$ is constant on $(S_{t_0})_{\rm red}$, and hence the image of $\phi\big\vert_{S_{t_0}}$ is singleton. 

	Let $W$ be the scheme-theoretic image of $\phi$. 
	Since $f : S \to T$ is proper and $\op{Gr}_T(d, E)$ is separated over $T$ \cite{FGA-Exp, HL}, 
	the map $\phi$ is proper \cite{Hart}. 
	Thus $\phi : S \to W$ is surjective, 
	$q':= q\big\vert_W : W \to T$ is proper, and their composition $q\circ\phi = f$. 
	Since $\phi$ is constant on every closed fiber of $f$, 
	each closed fiber of $q'$ has singleton underlying space, 
	and hence $q'$ is quasi-finite by semicontinuity of fiber dimension \cite{Hart}. Since $q'$ is proper, it is finite. 
	Since $\phi : S \to W$ is schematically dominant, $q'_*\mc O_W \to f_*\mc O_S = \mc O_T$ is injective and the composition 
	\begin{equation*}
		\mc O_T \to q'_*\mc O_W \to f_*\mc O_S = \mc O_T
	\end{equation*}
	is the identity map. Therefore, the injective homomorphism $q'_*\mc O_W \to \mc O_T$ is also surjective, and hence it is an isomorphism. It follows that 
	$W \cong \underline{\Spec}_T(q'_*\mc O_W) \cong T$. 
	Therefore, $\phi : S \to \op{Gr}_T(d, E)$ factors through a section of the relative Grassmannian $q : \op{Gr}_T(d, E) \to T$. Pulling back its universal sequence gives a subbundle $E' \subset E$ with $f^*E' = A$ and $f^*(E/E') = B$. Then $E'$ and $E/E'$ are numerically flat by Lemma \ref{lem:nef}. 
	Since $f^*$ is fully faithful, it now follows from \cite[Proposition 2.21\,(a)]{DM} that $\widetilde{f}$ is faithfully flat. 
\end{proof}

\begin{remark}
	Unlike Langer's \cite[Lemma 8.1]{Lan1} and \cite[Lemma 2.2]{LanApprox}, we don't need flatness and reduced schematic fibers conditions in Proposition \ref{prop:properff}. 
	However, it is a subobject result, not a result asserting descent of every numerically flat bundle on $S$. 
\end{remark}


\subsection{Birational descent and rational pullback}\label{sec:birational-pullback}

Let $k$ be an algebraically closed field. 

\begin{lemma}[Reflexivity of a numerically flat direct image]\label{lem:reflexiveimage}
Assume that $\op{Char}(k) > 0$. 
Let  $f : Z \to X$ be a projective birational morphism of normal  projective algebraic varieties over $k$. Then $f_*V$ is reflexive, for any $V \in \NF(Z)$.
\end{lemma}

\begin{proof}
	Since $f$ is dominant and proper, $Z$ is integral and $V$ is locally free, the direct image $f_*V$ is torsion free and coherent. 
	Since $X$ is normal and $f$ is proper birational, $f_*\mc O_Z = \mc O_X$. 
	Then by \cite[Corollary 2.2]{HM} we have 
	\begin{equation*}
		\op{depth}(f_*V)_{\eta} \ge 2, \qquad \text{whenever } \  \op{codim}_X(\eta) \ge 2.
	\end{equation*}
	Since torsion-freeness gives depth $\ge 1$ at points of codimension one, $f_*V$ satisfies Serre's condition $S_2$ and hence is reflexive because $X$ is normal. 
\end{proof}

\begin{proposition}[Birational descent]\label{prop:normalbirat}
	Let $f : Z \to X$ be a projective birational morphism of normal projective $k$--varieties. If $X$ is smooth, then 
	\begin{equation*}
		f^* : \NF(X) \stackrel{\simeq}{\longrightarrow} \NF(Z)
	\end{equation*}
	is an exact tensor equivalence with quasi-inverse $f_*$. 
	In particular, for every $V \in \NF(Z)$ the sheaf $f_*V$ 
	is locally free and numerically flat, and the adjunction $f^*f_*V \to V$ is an isomorphism. 
\end{proposition}

\begin{proof}
	Suppose that $\op{Char}(k) = p >0$.  
	Let $F_Z$ and $F_X$ be the absolute Frobenius morphisms of $Z$ and $X$, respectively. Note that $f\circ F_Z = F_X\circ f$. 
	Given $V \in \NF(Z)$, let $V_m = (F_Z^m)^*V$ and $W_m = f_*V_m$, for $m \ge 0$.  
	Since $X$ is normal and $f$ is proper and birational, $f_*\mc O_Z = \mc O_X$. 
	Then the natural map 
	\begin{equation}\label{eqn:Frobinius-pull-backs-iso}
		F_X^*W_m \to f_*F_Z^*V_m = W_{m+1} 
	\end{equation}
	is an isomorphism on an open subset $U \subset X$ with $\op{Codim}_X(X\setminus U) \ge 2$. 
	Since $V_m$ is locally free and $F_X$ is flat by \cite[\href{https://stacks.math.columbia.edu/tag/0EC0}{Tag 0EC0}]{Stacks} and Frobenius pullback preserves numerical flatness \cite[\S\,1.2]{Lan1}, using Lemma \ref{lem:reflexiveimage} and induction on $m$ one can easily check that the above map \eqref{eqn:Frobinius-pull-backs-iso} is an isomorphism over $X$; c.f. \cite[Lemma 3.1]{HM}. In particular, $W_m = (F_X^m)^*(f_*V)$ is reflexive, for all $m \ge 1$. 
	To show $f_*V$ nef, we use \cite[Theorem 2.2 (3)]{Lan2}

Since $f$ is an isomorphism for $\dim(X) = 1$, we assume that $n := \dim(X) \ge 2$. Fix an ample divisor $H$ on $X$. 
Since $W_m$ is reflexive, it is locally free outside a closed subset of codimension $\ge 3$ in $X$. So we can choose a sufficiently general smooth complete intersection surface 
\begin{equation}\label{eqn:general-ci-surface}
	S = D_1\cap\cdots\cap D_{n-2}, \quad\ \text{with }\ D_j \in |a_jH|, \ \text{ for some } a_j > 0, 
\end{equation}
such that 
\begin{itemize}
	\item $W_m$ is locally free on $S$, and 
	\item $S\cap(X\setminus U)$ is finite; 
\end{itemize}
for $\dim(X) = 2$ we take $S = X$. 
Let $T'$ be the closure of the open surface $Z\times_X(S\cap U)$ in $Z\times_XS$; this is the main component of $Z\times_XS$ dominating $S$. Let $T'_{\rm nor}$ be the normalization of $T'$. 
By \cite{Lipman78} resolving singularities of $T'_{\rm nor}$ we obtain a smooth projective surface $T$ and a commutative diagram 
\begin{align*}
	\xymatrix{
	T \ar[d]_-{h} \ar[rr]^{\pi} && S \ar@{^(->}[d]^-{i} \\ 
	Z \ar[rr]^-{f} && X 
	}
\end{align*}
with $\pi$ birational, and $i : S \hookrightarrow X$ is  inclusion. 
Since $h^*V_m$ is a numerically flat vector bundle on $T$, birational descent for smooth surfaces \cite[Lemma 3.2]{HM} says that $\pi_*h^*V_m$ is a numerically flat vector bundle on $S$, and the natural map 
$$\pi^*\pi_*(h^*V_m) \to h^*V_m$$ 
is an isomorphism. Then pulling-back the adjunction map $f^*f_*V_m\to V_m$  by $h : T \to Z$, and then applying adjunction for $\pi$ we see that the natural map
\begin{equation*}
	{W_m}\big\vert_S = i^*f_*V_m \longrightarrow \pi_*h^*V_m 
\end{equation*}
is an isomorphism outside finitely many points. Since both sides are vector bundles on a smooth surface, the above isomorphism and its inverse extend across all points. 
Therefore, ${W_m}\big\vert_S = {f_*V_m}\big\vert_S$ is numerically flat, and hence by \cite[Theorem 2.2]{Lan2} it is strongly $H\big\vert_S$-semistable with 
$$\op{ch}_1(W_m\big\vert_S)\cdot H\big\vert_S = 0 \quad 
\text{ and } \quad \int_S\op{ch}_2(W_m\big\vert_S) = 0.$$ 
Since $W_m$ is locally free on $S$, and $a = a_1\cdots a_{n-2} > 0$ (see \eqref{eqn:general-ci-surface}), it follows that 
\begin{equation*}
	{\rm ch}_1(W_m)\cdot H^{n-1} = 0 \quad \text{ and } \quad 
	{\rm ch}_2(W_m)\cdot H^{n-2} = 0. 
\end{equation*} 
Then $W_m$ is $H$-semistable. 
For otherwise, there is a saturated subsheaf $A \subset W_m$ of positive $H$-slope $\mu_H(A)>0$. Since $W_m$ is reflexive, choosing $S$ sufficiently general with respect to $A$ also, the restriction of $A$ on $S$ would contradict semistability of ${W_m}\big\vert_S$. 
Since $W_m = (F_X^m)^*(f_*V)$, it follows that $f_*V$ is strongly $H$--semistable with ${\rm ch}_1(f_*V)\cdot H^{n-1} = 0$ and ${\rm ch}_2(f_*V)\cdot H^{n-2} = 0$. Therefore, $f_*V$ is locally free and numerically flat by \cite[Theorem 2.2]{Lan2}.

Since the natural map $\varepsilon : f^*f_*V \to V$ is an isomorphism over $f^{-1}(U)$, its determinant $\det(\varepsilon)$ is a non-zero section of the numerically trivial line bundle $L = \det(V)\otimes\det(f^*f_*V)^\vee$. If it vanishes at some point, then its divisor of zeros would be a non-zero effective Cartier divisor having a positive intersection with a suitable power of an ample divisor, contradicting numerical triviality of $L$. Thus, $\varepsilon$ is an isomorphism. 
This, together with Lemma \ref{lem:ff}, proves the assertion in positive characteristic.

In characteristic $0$, resolving singularities we get a projective birational morphism $h : T \to Z$ with $T$ smooth and projective over $k$. 
Then applying weak factorization theorem \cite[Theorem 0.1.1]{AKMW} to the composition 
$$u : T \stackrel{h}{\longrightarrow} Z \stackrel{f}{\longrightarrow} X,$$ 
we get a finite sequence of birational maps of smooth projective $k$--varieties 
\begin{equation}
	T = T_0 \dashrightarrow T_1 \dashrightarrow \cdots \dashrightarrow T_N = X, 
\end{equation}
whose composition is $u = f\circ h$ and each step $T_i \dashrightarrow T_{i+1}$ or its inverse is a blowup along a smooth subvariety. Moreover, there is an index $i_0$ such that $T_i \dashrightarrow T$ is a projective morphism for all $i \leq i_0$, and $T_i \dashrightarrow X$ is a projective morphism for all $i \geq i_0$; see \cite[Theorem 0.1.1]{AKMW}. Composing the former morphisms with $u$, we see that all the $T_i$ are varieties over $X$, and all the above blowups are morphisms over $X$. Therefore, applying \cite[Lemma 8.3]{Lan1} we see that $u^* : \NF(X) \to \NF(T)$ is an equivalence of categories. Then essential surjectivity of $u^*$ gives $W \in \NF(X)$ such that $h^*V \cong u^*W = h^*f^*W$. Since $h$ is proper birational and $Z$ is normal, using projection formula we have $V \cong f^*W$. Since $f_*\mc O_Z = \mc O_X$, we have $f_*V \cong f_*f^*W \cong W\otimes f_*\mc O_Z \cong W$. Thus, $f_*V$ is locally free and numerically flat. Thus, $f^*$ is quasi-inverse to $f_*$, and the natural map $\varepsilon : f^*f_*V \to V$ is an isomorphism. 
\end{proof}

\begin{theorem}[Rational pullback]\label{thm:rational-pullback}
Let $r : X \dashrightarrow Y$ be a rational map of projective $k$--varieties with $X$ smooth, and let $U \subseteq X$ be the domain of definition of $r$. 
Let $Z$ be the normalized graph of $r$ with the projections $p : Z \to X$ and $f : Z \to Y$. 
Then the composite functor (called the \emph{rational pullback}) 
\begin{align*}
	r^\natural : \NF(Y) \stackrel{f^*}{\longrightarrow} 
	\NF(Z) \stackrel{p_*}{\longrightarrow} \NF(X)
\end{align*}
is an exact tensor functor, and it agrees with the usual pullback by $r$ over $U$. 
Moreover, $r^\natural$ is independent of the chosen normal projective model resolving $r$, up to the unique tensor isomorphism extending this identification. 
\end{theorem}

\begin{proof}
	Since $p : Z \to X$ is a projective birational map of normal projective $k$--varieties with $X$ smooth over $k$, by Proposition \ref{prop:normalbirat} the pullback functor $p^* : \NF(X) \to \NF(Z)$ is an exact tensor equivalence with quasi-inverse $p_*$. 
	Since pullback along $f$ preserves numerical flatness, the composition 
	\begin{align*}
		r^\natural : \NF(Y) \stackrel{f^*}{\longrightarrow} 
		\NF(Z) \stackrel{p_*}{\longrightarrow} \NF(X)
	\end{align*}
	is an exact tensor functor. 
	Since $p^*$ is essentially surjective, $f^*E \cong p^*\widetilde{E}$, for some $\widetilde{E} \in \NF(X)$. Since $p^{-1}(U) \to U$ is an isomorphism, restricting the isomorphism $f^*E \cong p^*\widetilde{E}$ over $p^{-1}(U)$ we see that $r^\natural(E)\big\vert_U = p_*f^*E\big\vert_U$. 
	
	Given normal projective models  
	\[
	X \xleftarrow{p_1} Z_1\xrightarrow{f_1}Y 
	\quad \text{ and } \quad 
	X\xleftarrow{p_2} Z_2 \xrightarrow{f_2}Y
	\]
	resolving $r : X \dashrightarrow Y$, 
	let $M$ be the normalization of the component of $Z_1\times_X Z_2$ that dominates both $Z_1$ and $Z_2$. Let $h_i$ be the composite map $M \to Z_1\times_X Z_2 \to Z_i$, for $i \in \{1, 2\}$, and let $\phi := p_1\circ h_1 = p_2\circ h_2$. 
	\begin{equation}
		\xymatrix{
			&& M \ar[dl]_-{h_1} \ar[dr]^-{h_2} && \\
			& Z_1 \ar[dl]_-{p_1} \ar[drrr]_-{f_1} && Z_2 \ar[dlll]^-{p_2} \ar[dr]^-{f_2} \\ 
			X \ar@{-->}[rrrr]_-{r} &&&& Y
		}
	\end{equation}
	Since $f_1\circ h_1$ and $f_2\circ h_2$ agree on a dense open subset of $M$ and $Y$ is separated, they agree everywhere. 
	Let $F_i = p_{i*}f_i^*E$, for $i \in \{1, 2\}$. Since $p_i^*\circ p_{i*} \simeq {\rm id}$, we have 
	\[
		\phi^*F_1 \cong (f_1h_1)^*E = (f_2h_2)^*E \cong \phi^*F_2, 
	\]
	Since $\phi^*$ is fully faithful by Proposition \ref{prop:normalbirat}, 
	it follows that $F_1 \cong F_2$.  
\end{proof}

\begin{corollary}[Functoriality]\label{cor:rational-pullback-functorial}
	Let $r : X {\dashrightarrow} Y$ and $s : Y {\dashrightarrow} T$ be rational maps of projective $k$--varieties, 
	with $X$ and $Y$ smooth, and 
	the image of $r$ intersects the domain of $s$. 
	Then there is a canonical tensor isomorphism 
	\begin{equation*}
		(s\circ\,r)^\natural \simeq r^\natural\circ\,s^\natural. 
	\end{equation*}
	Moreover, if $\op{Char}(k) = p > 0$, then for any rational map $r : X \dashrightarrow Y$ of projective $k$--varieties with $X$ smooth (and $Y$ not necessarily smooth), rational pullback commutes with Frobenius pullbacks: 
	\begin{equation*}
		F_X^*\circ\,r^\natural \simeq r^\natural\circ\,F_Y^*. 
	\end{equation*}
\end{corollary}

\begin{proof}
	Resolve $r$ and $s$ by normalized projective graphs $(Z_r, p_r, f_r)$ and $(Z_s, p_s, f_s)$, respectively, as in Theorem \ref{thm:rational-pullback}. 
	Since $p_s : Z_s \to Y$ is birational and the image of $r$ intersects the domain of $s$, the composition of $f_r : Z_r \to Y$ with the rational inverse of $p_s$ gives a rational map 
	$$\phi : Z_r \stackrel{f_r}{\longrightarrow} Y \stackrel{p_s^{-1}}{\dashrightarrow} Z_s.$$ 
	Normalizing the graph of $\phi$ we get a normal projective model $(W, p_\phi, f_\phi)$ for $\phi$. 
	\begin{equation}
		\xymatrix{
			&& W \ar[dl]_-{p_\phi} \ar[dr]^-{f_\phi} && \\ 
			& Z_r \ar[dl]_-{p_r} \ar[dr]^-{f_r} \ar@{-->}[rr]^-{\phi} && Z_s \ar[dl]_-{p_s} \ar[dr]^-{f_s} & \\ 
			X \ar@{-->}[rr]^-{r} && Y \ar@{-->}[rr]^-{s} && T 
		}
	\end{equation}
	Let $a := p_r\circ p_\phi$ and $t := f_s\circ f_\phi$. 
	Note that 
	\begin{itemize}
		\item $a$ is a projective birational map, 
		\item $(W, a, f_r\circ p_\phi)$ resolves $r$,  
		\item $(W, a, t)$ resolves $s\circ r$, and 
		\item $f_r\circ p_\phi = p_s\circ f_\phi$ on $W$, because $W$ is integral and $Y$ is separated. 
	\end{itemize}
	Since for any $E \in \NF(T)$ using Theorem \ref{thm:rational-pullback} we have 
	\begin{equation*}
		p_r^*(r^\natural(s^\natural(E))) \cong f_r^*(s^\natural(E)) 
		\quad \text{ and } \quad 
		p_s^*(s^\natural(E)) \cong f_s^*E, 
	\end{equation*}
	using $f_r\circ p_\phi = p_s\circ f_\phi$ on $W$ we have 
	\begin{align*}
			a^*r^\natural(s^\natural E)
			\cong p_\phi^*f_r^*(s^\natural E)
			\cong f_\phi^*p_s^*(s^\natural E) 
			\cong f_\phi^*f_s^*E 
			\cong t^*E.
	\end{align*}
	Since $(W, a, t)$ resolves $s\circ r$, model independence assertion of Theorem \ref{thm:rational-pullback} gives
	\begin{equation}
		a^*(s\circ r)^\natural E \cong t^*E. 
	\end{equation}
	Since $a^*$ is fully faithful by Proposition \ref{prop:normalbirat}, we have $(s\circ r)^\natural E \cong r^\natural(s^\natural E)$, as required. 
	
	For the second assertion we do not need smoothness of $Y$. Since $p_r^*$ is fully faithful, and for any $E \in \NF(Y)$ we have 
	\begin{align*}
		p_r^*F_X^*(r^\natural E)
		\cong F_{Z_r}^*p_r^*(r^\natural E) 
		\cong F_{Z_r}^*f_r^*E 
		\cong f_r^*F_Y^*E 
		\cong p_r^*r^\natural(F_Y^*E), 
	\end{align*}
	the second assertion follows. 
\end{proof}


\subsection{Homomorphism along GIT quotient}\label{sec:hom-of-fgp-along-GIT-quotient}
Let $X$ be a connected smooth projective algebraic variety over an algebraically closed field $k$. Let $G$ be a connected reductive affine algebraic $k$--group acting on $X$, and let $L$ be a $G$--linearized ample line bundle on $X$. Assume that $U := X^{ss}(L) \ne \emptyset$, and let 
\begin{equation}\label{eqn:Quotient-map-for-GIT-quotient}
	q : U \longrightarrow Q := X\git_LG 
\end{equation}
be the associated quotient map. Note that $Q$ is a normal projective variety, and $q$ defines a rational map $r : X \dashrightarrow Q$.

\begin{lemma}[The graph has trivial Stein factor]\label{lem:stein-factor-trivial-for-graph}
	With the above assumptions, 
	for any normalized graph $(Z, p, f)$ of the rational map $r : X \dashrightarrow Q$, we have $f_*\mc O_Z = \mc O_{Q}$. 
\end{lemma}

\begin{proof}
	Let $\Gamma$ be the reduced closure in $X\times Q$ of the graph of $q : U \to Q$. 
	Since $r$ is $G$--invariant, the induced $G$--action on $X\times Q$ given by 
	\begin{equation}
		g\cdot(x, y) := (gx, y), 
	\end{equation}
	preserves the open graph $\Gamma_U = \{(u, v) \in U\times Q : q(u) = v\}$, and hence gives rise to a $G$--action on $\Gamma = (\overline{\Gamma_U})_{\rm red}$. Since $Z$ is normal and $G$ is smooth, the product $G\times Z$ is normal. Then by universal property of normalization the above $G$--action lifts to $Z$. The action identities hold on the dense open graph and hence everywhere because $G\times Z$ is reduced and $Z$ is separated. Thus $f$ is $G$--invariant. Since $f : Z \to Q$ is proper, by Stein factorization theorem it decomposes as 
	\[
		f : Z \stackrel{f'}{\longrightarrow} Q' := \Spec_Q(f_*\mc O_Z) \stackrel{t}{\longrightarrow} Q,
	\]
	where $f'$ is proper and $t$ is finite. 
	Flat base change by $G$ makes this relative spectrum construction equivariant, so the action descends to $Q'$ over $Q$. Every $G$-orbit of a closed point of $Q'$ is contained in a finite fiber of $t$. Since $G$ is connected, this orbit is a single point. Since $Q'$ is reduced and $G$ is smooth, the product $G\times Q'$ is reduced. Equality of the action and projection on all closed points therefore proves that the action on $Q'$ is trivial as a morphism of schemes.

	Over $U$, the graph is isomorphic to $U$, and the resulting map $U \to Q'$ is $G$--invariant; so the categorical property of the quotient map $q : U \to Q$ gives a unique morphism $s : Q \to Q'$ satisfying $t\circ s = {\rm id}_Q$. 
	Since the map $U \hookrightarrow Z \to Q'$ is dominant, and $s\circ\,t$ is the identity on its image, separatedness and reducedness of $Q'$ give $s\circ\,t = {\rm id}_{Q'}$. Thus, $t$ is an isomorphism. 
\end{proof}

\begin{theorem}[Arbitrary characteristic comparison]\label{thm:algebraic-intro}
	With $X,G,L,U,Q$ as above in arbitrary characteristic, and let $(Z, p, f)$ be the normalized graph of $r$. Then 
	\begin{enumerate}[(i)]
		\item $r^{\natural} = p_*f^* : \NF(Q) \longrightarrow \NF(X)$ is a canonical fully faithful exact tensor functor, with its image closed under subobjects and quotients; 
		\item for any $x \in U(k)$, the induced homomorphism 
		$r_*^S : \pi_1^S(X, x) \to \pi_1^S(Q, q(x))$ is faithfully flat; and 
		\item the rational pullback $r^\natural$ commutes with Frobenius pullbacks in positive characteristic. 
	\end{enumerate}
\end{theorem}

\begin{proof}
	Theorem~\ref{thm:rational-pullback} constructs $\rpb$ on the entire category of numerically flat bundles. Lemma~\ref{lem:stein-factor-trivial-for-graph} and Proposition~\ref{prop:properff} show that $f^*$ is fully faithful with image closed under subobjects and quotients. The equivalence $p^*$ transports these properties to $\rpb$. Evaluation at the point of $Z$ lying over $x\in U(k)$ identifies the relevant fiber functors, giving faithful flatness of $r_*^S$. Frobenius compatibility is shown in  Corollary~\ref{cor:rational-pullback-functorial}.
\end{proof}

\begin{corollary}\label{cor:allchar}
	Under the above hypotheses, the following statements hold.
	\begin{enumerate}[(i)]
		\item Rational pullback is injective on isomorphism classes of numerically trivial line bundles.
		\item For $E,F\in\NF(Q)$ there is a natural injection
		\[
		H^1(Q,E^\vee\otimes F)\lhook\joinrel\longrightarrow
		H^1(X,(\rpb E)^\vee\otimes\rpb F).
		\]
		\item The Tannakian monodromy group of each $E\in\NF(Q)$ is identified with that of $\rpb E$ under the comparison of fibers.
	\end{enumerate}
\end{corollary}

\begin{proof}
	The first assertion follows from fully faithfulness. Every extension of numerically flat bundles is numerically flat, so the groups in the second assertion are first extension groups in the corresponding Tannakian categories. An exact fully faithful functor induces an injection on such groups: a splitting or equivalence of pulled-back extensions descends by full faithfulness. The third assertion follows because $\rpb$ identifies the tensor subcategory generated by $E$, including all its subquotients, with that generated by $\rpb E$.
\end{proof}

\begin{remark}
	The isomorphism of \'etale fundamental groups in \cite[Theorem 3.3]{BHP} does not a priori imply that the kernel at the level of $\pi_1^S$ is trivial. 
\end{remark}


\section{GIT comparison in characteristic-zero} \label{sec:complex}

\subsection{A comparison principle over $\mathbb{C}$}\label{sec:principle}

All varieties in this subsection are defined over $\bb C$. 
Following \cite[Definition 2.14]{GKPT} 
we say that a normal variety $T$ is \emph{of klt type} if there is an effective $\bb Q$--Weil divisor $\Delta$ on $T$ such that $(T, \Delta)$ is klt; c.f. \cite[\S\,2]{Kolar-Mori-1989-book}. 
Let $T$ be a projective normal variety of klt type;  fix an ample divisor $H$ on $T$. 
For any integer $p \ge 1$, we denote by $\Omega_T^{[p]}$ the reflexive sheaf $(\Omega_T^p)^{\vee\vee}$. 

\begin{definition}\cite[Definition 2.22]{GKPT}
	A {\it Higgs sheaf} on $T$ is a pair $(E, \theta)$, where $E$ is a coherent sheaf on $T$ and $\theta : E \to E\otimes\Omega_T^{[1]}$ is an $\mc O_T$--module homomorphism such that $\theta\wedge\theta = 0$. 
\end{definition}

For $d := \dim T \geq 2$, following \cite[Notation 3.1]{GKPT} let $\Higgs^0(T)$ be the category of locally free Higgs sheaves of finite ranks that are slope semistable with respect to $H$ and satisfy
\begin{equation}
	\ch_1(E)\cdot\,H^{d-1} = \ch_2(E)\cdot\,H^{d-2} = 0.
\end{equation}
Note that the category $\Higgs^0(T)$ is independent of $H$ by \cite[Theorem 3.9]{GKPT}. 

\begin{lemma}[The zero-Higgs subcategory]\label{lem:zero}
	For a normal projective variety $T$ over $\bb C$ of klt type with $\dim T \geq 2$, the assignment $E\mapsto(E,0)$ identifies $\NF(T)$ with the full subcategory of $\Higgs^0(T)$ having zero Higgs field.
\end{lemma}

\begin{proof}
	Let $E \in \NF(T)$. Choose any projective resolution $f : \widetilde T \to T$ with $\widetilde{T}$ smooth and projective. Since $f^*E \in \NF(\widetilde{T})$, we have $(f^*E, 0) \in \Higgs^0(\widetilde T)$. Then $(E,0)\in\Higgs^0(T)$ by \cite[Theorem 3.9]{GKPT}. Conversely, given any $(E, 0) \in \Higgs^0(T)$, we have $(f^*E, 0) \in \Higgs^0(\widetilde{T})$ by \cite[Theorem 3.9]{GKPT}, and hence $f^*E$ is numerically flat by \cite[Theorem 2.2]{Lan2}. Then $E \in \NF(T)$ by Lemma~\ref{lem:nef}. Hence the result follows. 
\end{proof}

\begin{lemma}[Reflection of a zero Higgs field]\label{lem:reflect}
	Let $f : T \to S$ be a dominant morphism of normal complex varieties. Assume that $S$ is of klt type. Let $(E, \theta)$ be a locally free Higgs sheaf on $S$. If the pull-back of $\theta$ vanishes on $T$, then $\theta = 0$.
\end{lemma}

\begin{proof}
	By abuse of notation, the pulled-back Higgs field $f^*\theta \in H^0(T, \sEnd(f^*E)\otimes\Omega_T^{[1]})$ is defined to be the composite homomorphism \cite[\S\,2.7.2]{GKPT}
	\begin{equation}
		f^*E \stackrel{f^*\theta}{\longrightarrow} f^*(E\otimes\Omega_S^{[1]}) \cong f^*E\otimes f^*\Omega_S^{[1]} \stackrel{{\rm Id}_{f^*E}\otimes\,d_{\rm refl}f}{\longrightarrow} f^*E \otimes\Omega_T^{[1]}, 
	\end{equation}
	where $d_{\rm refl}f : f^*\Omega_S^{[1]} \to \Omega_T^{[1]}$ is the morphism of sheaves induced by $f$ in \cite[Theorem 1.3]{Kebekus-2013}. 
	Let $k(S)$ and $k(T)$ be the function fields of $S$ and $T$, respectively. 
	Since $f$ is dominant, the field extension $k(S) \subset k(T)$ is separably generated, and the natural map 
	\[
		\Omega^1_{k(S)/\bb C}\otimes_{k(S)}k(T) \longrightarrow\Omega^1_{k(T)/\bb C}
	\]
	is injective. Its vanishing therefore implies that the original Higgs field $\theta$ vanishes generically, and hence everywhere because $\mathcal End(E)\otimes\Omega_S^{[1]}$ is torsion free and $S$ is integral. 
\end{proof}

\begin{theorem}[Topological to numerical comparison]\label{thm:principle}
	Let $f : T \to S$ be a surjective morphism of connected complex projective varieties of klt type. 
	If
	\[
		f_* : \pi_1^{\rm top}(T^{\rm }, t) \longrightarrow \pi_1^{\rm top}(S^{\rm }, f(t)) 
	\]
	is an isomorphism, then $f^* : \NF(S) \to \NF(T)$ is an exact tensor equivalence, and the induced map $f_*^S : \pi_1^S(T, t) \to \pi_1^S(S, f(t))$ is an isomorphism of affine group-schemes. 
\end{theorem}

\begin{proof}
	Replacing $f$ by $f\times{\rm id}_{\bb P^2} : T\times\bb P^2 \to S\times\bb P^2$, we may assume that $\dim T \geq 2$ and $\dim S \geq 2$. Indeed, this does not change the topological fundamental groups, the products are again of klt type, and the pullback functors $\NF(T) \to \NF(T\times\bb P^2)$ and $\NF(S) \to \NF(S\times\bb P^2)$ are equivalences of categories by \cite[Theorem 4.1]{Lan2} and \cite[Proposition 8.2]{Lan1}. 
	
	Since finite-dimensional complex local systems on a connected complex analytic space are given by finite-dimensional representations of its topological fundamental group, the isomorphism $f_* : \pi_1^{\rm top}(T^{\rm }, t) \longrightarrow \pi_1^{\rm top}(S^{\rm }, f(t))$ induces an equivalence of finite dimensional complex local systems 
	\begin{equation}
		f^* : \LSys(S^{\rm }) \longrightarrow \LSys(T^{\rm }).
	\end{equation}
	Then the nonabelian Hodge correspondence \cite[Theorems 3.4 and 3.5]{GKPT} provide vertical equivalences in the following diagram 
	\begin{equation}\label{eqn:diag-top-to-Num-equiv}
		\xymatrix{
			\LSys(S^{\rm }) \ar[d]_-{\simeq} \ar[rr]^-{f^*}_-{\simeq} && \LSys(T^{\rm }) \ar[d]^-{\simeq} \\ 
			\Higgs^0(S) \ar[rr]^-{f^*} && \Higgs^0(T) 
		}
	\end{equation}
	Since the above diagram commutes up to a natural isomorphism, the bottom arrow is an equivalence of categories. 
	
	Given $E \in \NF(T)$, by essential surjectivity of the bottom arrow in \eqref{eqn:diag-top-to-Num-equiv} there exists an $(F, \theta) \in \Higgs^0(S)$ and an isomorphism 
	$$\phi : f^*(F, \theta) \stackrel{\cong}{\longrightarrow} (E, 0).$$
	Then $\theta = 0$ by Lemma \ref{lem:reflect}, and hence by Lemma \ref{lem:zero} $F \in \NF(S)$ with $f^*F \cong E$. 
	Thus 
	\begin{equation}\label{eqn:pullback-at-NF}
		f^* : \NF(S) \to \NF(T) 
	\end{equation}
	is essentially surjective. Since any vector bundle homomorphism between zero Higgs objects is a homomorphism of Higgs sheaves, full faithfulness of \eqref{eqn:pullback-at-NF} follows from that of $f^* : \Higgs^0(S) \to \Higgs^0(T)$. Thus \eqref{eqn:pullback-at-NF} is an equivalence of categories. 
	Clearly \eqref{eqn:pullback-at-NF} is an exact tensor functor. Since the evaluation identifies fiber functors, the last assertion follows from the standard Tannakian formalism. 
\end{proof}

\begin{definition}[Relative nefness]
	Let $f : T \to S$ be a projective morphism of quasi-projective varieties. Let $E$ be a locally free coherent sheaf on $T$. Let $\bb P(E) \to T$ be the projective bundle over $T$, and $\delta : \bb P(E) \to T \stackrel{f}{\to} S$. 
	\begin{enumerate}[(i)]
		\item $E$ is said to be {\it $f$-nef} if $[\mc O_{\bb P(E)}(1)]\cdot C \ge 0$, for every irreducible curve $C \subset \bb P(E)$ such that $\delta(C)$ is a point. 
		\item $E$ is said to be {\it $f$-numerically flat} if both $E$ and $E^\vee$ are $f$-nef. 
	\end{enumerate}
\end{definition}

\begin{proposition}[Birational descent to klt type]\label{prop:birat}
	Let $f : T \to S$ be a projective birational morphism of normal complex projective varieties, with $S$ of klt type. 
	Then $f^* : \NF(S) \to \NF(T)$ is an exact tensor equivalence with quasi-inverse $f_* : \NF(T) \to \NF(S)$. 
	In particular, for any $t \in T(\bb C)$, the natural map $f_*^S : \pi_1^S(T, t) \to \pi_1^S(S, f(t))$ is an isomorphism of affine group-schemes. 
\end{proposition}

\begin{proof}
	Since pullback preserves nefness and commutes with dual, $f^*E \in \NF(T)$ for $E \in \NF(S)$. Clearly $f^*$ is an exact tensor functor on numerically flat bundles. Since any $E \in \NF(T)$ is automatically $f$-numerically flat, by \cite[Theorem 5.1]{GKPT} there exists a vector bundle $F$ on $S$ such that $f^*F \cong E$. 
	Since $f$ is surjective, $F \in \NF(S)$ by Lemma \ref{lem:nef}. Thus $f^*$ is essentially surjective. 
	
	Since $f$ is proper birational and $S$ is normal, using Stein factorization we have $f_*\mc O_T = \mc O_S$. Then $f^*$ is fully faithful by projection formula; see Lemma~\ref{lem:ff}. Since $E \cong f^*F$, applying $f_*$ and projection formula again we have 
	\begin{equation*}
		f_*E \cong f_*f^*F \cong F\otimes\,f_*\mc O_T \cong F, 
	\end{equation*}
	and hence $f^*f_*E \cong E$. Thus, $f_*$ is a quasi-inverse of $f^*$ for numerically flat bundles. Hence the result follows. 
\end{proof}


\subsection{The projective GIT comparison}\label{sec:git}

Recall the setup introduced in \S\,\ref{sec:hom-of-fgp-along-GIT-quotient}: 
$X$ is a smooth projective variety over an algebraically closed field $k$, $G$ is a connected reductive affine algebraic group over $k$ acting on $X$, $L$ is a $G$--linearized ample line bundle on $X$, and $q : X \dashrightarrow Q := X^{ss}\git_LG$ is the rational map given by the GIT quotient.

\begin{theorem}[Characteristic-zero comparison]\label{thm:char-zero-comparison}
	Assume that $\op{Char}(k) = 0$. Then the following holds. 
	\begin{enumerate}[(i)]
		\item There is a canonical exact tensor equivalence
		\begin{equation*}
			r^{\natural} : \NF(Q) \xrightarrow{\sim} \NF(X), 
		\end{equation*}
		whose restriction to $U := X^{ss}$ agrees with the pullback $q^*$ (see \eqref{eqn:Quotient-map-for-GIT-quotient-intro}). 
		
		\item Let $Z$ be smooth and projective with a projective birational morphism $p : Z \to X$ that is an isomorphism over $U$. 
		If $r\circ p$ extends to a morphism $f : Z \to Q$, then 
		\begin{equation}\label{eq:comparison}
			r^{\natural}=p_*f^*,\qquad
			(r^{\natural})^{-1}=f_*p^*.
		\end{equation}
		
		\item For $x\in U(k)$ and $y=q(x)$, the equivalence $r^\natural$ induces an isomorphism of affine group-schemes 
		\[
		r_*^S:\ps(X,x)\xrightarrow{\sim}\ps(Q,y).
		\]
	\end{enumerate}
\end{theorem}

We prove it for $k = \bb C$ first, while the arbitrary characteristic-zero case would be treated in the next subsection. 

\begin{proof}[Proof of Theorem~\ref{thm:char-zero-comparison} over $\bb C$]
Let $V$ be the maximal open subset of $X$ on which $r$ is defined. 
Resolve the rational map $r$ by a projective birational morphism $p : Z \to X$ with $Z$ smooth projective such that $p\big\vert_{p^{-1}(V)} : p^{-1}(V) \to V$ is an isomorphism. Then the projection onto the second factor gives a surjective morphism $f : Z \to Q$ and, for $x \in U(\bb C)$, a unique point $z \in Z(\bb C)$ with $p(z) = x$. 
Since $Q$ is proper and $X$ is smooth, $\op{Codim}_X(X\setminus V) \ge 2$ by valuative criterion \cite{Hart}. 
Then the inclusion map $i : V \hookrightarrow X$ induces an isomorphism $i_*^{\rm top} : \pi_1^{\rm top}(V, x) \to \pi_1^{\rm top}(X, x)$, and hence the composite map 
\[
 h := (r\big\vert_V)_*^{\rm top}\circ(i_*^{\rm top})^{-1} : \pi_1^{\rm top}(X, x) \longrightarrow \pi_1^{\rm top}(Q, y),
\]
is an isomorphism by \cite[Theorem 4.4]{BHP}; here we may assume that $L$ is very ample, because replacing $L$ by a positive power does not change the quotient. Consider the following diagram. 
\begin{equation}
	\xymatrix{
		p^{-1}(V) \ar@{^(->}[rr]^-{j} \ar[d]_-{\cong} && Z \ar[dl]_-{p} \ar[dr]^-{f} & \\ 
		V \ar@{^(->}[r]^-{i} & X \ar@{-->}[rr]^-{r} && Q 
	}
\end{equation}
Since $j_*^{\rm top} : \pi_1^{\rm top}(p^{-1}(V), z) \to \pi_1^{\rm top}(Z, z)$ is surjective and $p_*^{\rm top}\circ j_*^{\rm top} = i_*^{\rm top}$, it follows that $p_*^{\rm top}$ is an isomorphism. Since $f = r\circ p$ on $p^{-1}(V)$, we have $f_* = h\circ p_*^{\rm top}$. Thus, $f_*^{\rm top} : \pi_1^{\rm top}(Z, z) \to \pi_1^{\rm top}(Q, y)$ is an isomorphism.

Since $Z$ is smooth and $Q$ is a connected normal projective variety of klt type by \cite[Corollary 2]{BGLM}, the pullback functor $f^* : \NF(Q) \to \NF(Z)$ is an exact tensor equivalence by Theorem~\ref{thm:principle}. 
We claim that $f_*$ is a quasi-inverse of $f^*$ on $\NF(Z)$. 
Let $\widetilde{\Gamma}$ be the normalized graph $\Gamma$ of $r$, 
with the projection $g : \widetilde{\Gamma} \to Q$. 
Since $Z$ is smooth, and hence is normal, the morphism 
$(p, f) : Z \to \Gamma$ factors through a proper birational morphism 
$h : Z \to \widetilde{\Gamma}$ such that   
\begin{equation}\label{eq:smoothgraphstein}
	h_*\mc O_Z = \mc O_{\widetilde{\Gamma}} \quad \text{ and } \quad 
	f_*\mc O_Z = g_*\mc O_{\widetilde{\Gamma}} = \mc O_Q; 
\end{equation}
see Lemma~\ref{lem:stein-factor-trivial-for-graph}. 
Then for any $F \in \NF(Q)$, the natural map $F \to f_*f^*F$ is an isomorphism by projection formula. 
Since $f^* : \NF(Q) \to \NF(Z)$ is essentially surjective, the natural map $f^*f_*E \to E$ is an isomorphism, for every $E \in \NF(Z)$. Thus $f_*$ is a quasi-inverse of $f^*$ for numerically flat bundles. 
Proposition~\ref{prop:birat} similarly gives $p^* : \NF(X) \to\NF(Z)$ a tensor exact equivalence with a quasi-inverse $p_* : \NF(Z) \to \NF(X)$. 
Then the composition $r^\natural = p_*\circ f^*$ gives the required equivalence in \eqref{eq:comparison}. 
Moreover, $p$ being an isomorphism over $U$, we may identify $f$ with $q$ over $U$. 

For independence, take two such smooth projective resolutions $Z_1$ and $Z_2$ of $r$. Let $W$ be a smooth projective resolution of the component of $Z_1\times_XZ_2$ dominating $X$. Then the induced two maps from $W$ to $Q$ agree on a dense open set and therefore agree globally. If $E_i \in \NF(X)$ is constructed from $F \in \NF(Q)$ using $Z_i$, both pullbacks to $W$ are naturally the pullback of $F$. Then fully faithfulness of $\NF(X) \to \NF(W)$ gives the compatible natural isomorphism $E_1 \simeq E_2$. Uniqueness after pullback gives its cocycle property and compatibility with tensor products. 

Now let $(Z, p, f)$ be as in part (ii). Then $r^\natural \cong p_*f^*$ by Theorem~\ref{thm:rational-pullback}, and hence $f^* \cong p^*r^\natural$ is an equivalence of categories. Since $f_*\mc O_Z = \mc O_Q$ as in \eqref{eq:smoothgraphstein}, it follows from the projection formula that $f_*$ is a quasi-inverse of $f^*$. Hence $(r^\natural)^{-1} \cong f_*p^*$. This proves part (ii). 
Part (iii) follows from the standard Tannakian argument. 
\end{proof}

\subsection{Descent to arbitrary characteristic-zero fields}

\begin{proposition}[Descent in characteristic zero]\label{prop:charzero}
	Theorem \ref{thm:char-zero-comparison} holds for any algebraically closed field $k$ of characteristic zero. 
\end{proposition}

\begin{proof}
We use the complex case proved above and descend the actual adjunction morphism. 
Let $k$ be an algebraically closed field of characteristic zero. 
Fix $E\in\NF(X)$. Choose a resolution of the indeterminacy of 
$r : X \dashrightarrow Q$, given by a pair of morphisms $p : Z \to X$ and 
$f : Z \to Q$ as in proof of the Theorem~\ref{thm:char-zero-comparison}, 
and put $V = p^*E$. Choose a subfield $K\subset k$, finitely generated over $\mathbb Q$, over which all the varieties, morphisms, action, linearization, 
and the bundle $E$ are defined. 
We denote them by the subscript $K$. 
We may assume that $X_K$ and $Z_K$ are geometrically smooth and integral, 
and that $G_K$ is connected and reductive. The morphism $p_K$ is projective 
birational and isomorphic over $U_K$. We may also take $Q_K$ to be the 
GIT quotient $X_K\git_{L_K}G_K$. Note that formation of the invariant section ring 
commutes with field extension. In each degree, invariants are the kernel of 
the coaction minus the trivial coaction. Flatness of field extension preserves 
this kernel. Thus formation of the quotient also commutes with field extension. 
The semistable opens have the same compatibility. Smoothness, geometric 
integrality, and the properties of the displayed diagram descend after 
enlarging $K$ if necessary.

Fix an embedding $K \hookrightarrow \bb C$. 
Then $E_{\bb C} := E_K\otimes_K{\bb C}$ is numerically flat. 
To see this, fix an algebraically closed field $\Omega$ together with embeddings of $k$ and $\bb C$ into $\Omega$ which agree on $K$, and write $E_{\Omega} := E_K\otimes_K\Omega$. 
Note that if $A$ is an ample line bundle on a projective scheme, then a line bundle $M$ on it is nef if and only if $A\otimes M^{\otimes m}$ is ample, for all $m \geq 0$. Since ampleness is preserved and reflected by field extensions, applying this criterion to the tautological line bundles on $\bb P(E)$ and $\bb P(E^\vee)$ we see that numerical flatness is preserved and reflected by extensions of algebraically closed fields. 
Since $E$ is numerically flat, so is $E_\Omega \cong E_{\bb C}\otimes_{\bb C}\Omega$, and hence $E_{\bb C}$ is numerically flat.

Set $F_K=(f_K)_*V_K$, a coherent sheaf on $Q_K$. Then flat base change gives
\[
	F_K\otimes_K\bb C \cong (f_{\bb C})_*V_{\bb C}.
\]
The complex comparison and $p_{\CC}^*$-equivalence then show that the right side is a vector bundle and that
\[
 f_{\CC}^*(F_K\otimes_K\CC)\longrightarrow V_{\CC}
\]
is an isomorphism. Local freeness and this isomorphism descend faithfully flatly to $K$, and then hold after extension to $k$. The resulting bundle $F=f_*p^*E$ is numerically flat by Lemma~\ref{lem:nef}. Hence every $E$ is in the image of $r^{\natural}$. Full faithfulness and essential surjectivity follows as in complex case. 
\end{proof}

\begin{corollary}
	\label{cor:nonclosed}
	Theorem \ref{thm:char-zero-comparison} holds over any field of characteristic zero provided $X$ is geometrically connected and smooth, $G$ is connected and reductive, and numerical flatness is understood geometrically. In particular, for any $x \in X^{ss}(k)$, we have an isomorphism of $S$--fundamental group-schemes $r_*^S : \pi_1^S(X, x) \to \pi_1^S(Q, r(x))$. 
\end{corollary}

\begin{proof}
	Choose the resolution diagram $(Z, p, f)$ for $r$ over $k$ and extend it to an algebraic closure $\overline{k}$, and apply Proposition~\ref{prop:charzero} there. Then use flat base change for the coherent pushforwards, followed by faithfully flat descent of local freeness and the adjunction isomorphisms to deduce the assertions over $k$. The tensor equivalence is compatible with evaluation at $x$ and $r(x)$. Hence the result follows. 
\end{proof}

\begin{corollary}[Descent on the semistable locus]\label{cor:descent}
For $E\in\NF(X)$, set $F=(r^{\natural})^{-1}E$. The comparison gives a functorial isomorphism $E|_U\simeq q^*F$. It equips $E|_U$ with a distinguished $G$-linearization, compatible with tensor operations. Every stabilizer acts trivially on the corresponding fiber. The bundle $F$ and its identification with $E$ are determined up to the unique compatible isomorphism supplied by the equivalence.
\end{corollary}
\begin{proof}
Use the inverse equivalence to obtain $F$ and the comparison isomorphism on $U$. Transfer the canonical linearization of $q^*F$ along that isomorphism. A stabilizer acts trivially because this bundle is pulled back from the quotient. A different choice of the inverse-equivalence identification is related by a unique compatible isomorphism; functoriality follows. The uniqueness here is the uniqueness provided by the comparison with $E$ on $X$, not a claim about arbitrary choices of linearization on $E|_U$.
\end{proof}


\section{Application}\label{sec:application}

Let $C$ be a connected smooth complex projective curve of genus $g \geq 2$, and let $G$ be a connected reductive affine algebraic group over $\bb C$. For $\delta \in \pi_1(G)$, let $M_G^\delta(C)$ be the moduli space of semistable principal $G$-bundles on $C$ of topological type $\delta$. 
As an application of our main theorem, we find the $S$--fundamental group-scheme of $M_G^\delta(C)$. 

\begin{proposition}
	\label{prop:principal-klt}
	$M_G^\delta(C)$ is a projective variety of klt type. 
\end{proposition}

\begin{proof}
	Let $\mc M_G^\delta$ be the moduli stack of all principal $G$--bundles on $C$ of topological type $\delta$, and let $\mathcal M_G^{\delta,\, ss}$ be the substack of all semistable principal $G$--bundles. 
	Note that $\mc M_G^\delta$ is smooth and locally of finite type, with affine diagonal \cite[Theorem 1.0.1 and Proposition 6.0.18]{WangBun}, and its semistable locus $\mc M_G^{\delta,\,ss}$ is open. Note that $\mc M_G^{\delta,\,ss}$ is of finite type by \cite[Theorem 1.2]{HollaNarasimhan}, and therefore is a smooth, quasi-separated algebraic stack of finite type with affine diagonal. Its good moduli space $M_G^\delta(C)$ exists as a projective variety, see \cite{Ramanathan-thesis} and \cite[Section 1.1 and Lemma 3.14]{OlssonReppenTajakka}. 
	Then the good-moduli-space theorem \cite[Theorem 5]{BGLM} now shows that $M_G^\delta(C)$ is of klt type; in particular, it is normal.
\end{proof}

Set $A=G/[G,G]$, and let $\bar\delta \in \pi_1(A)$ be the image of $\delta$. Extension of structure group defines a morphism
\[
\varphi : M_G^\delta(C) \longrightarrow J_A^{\bar\delta}(C),
\]
where $J_A^{\bar\delta}(C)$ is the corresponding component of the moduli space of $A$-bundles. This component is a torsor under a product of copies of $\Pic^0(C)$. The morphism $\varphi$ is surjective: 
indeed, twisting by degree-zero bundles for the connected center of $G$ preserves semistability and topological type, and the induced map from the moduli of those bundles to $J_A^0(C)$ is an isogeny. 
For $[E] \in M_G^\delta(C)$, the topological isomorphism 
\[
\varphi_* : \pi_1^{\rm top}(M_G^\delta(C), [E]) \longrightarrow \pi_1^{\rm top}(J_A^{\bar\delta}(C), \varphi([E]))
\]
is proved in \cite[Corollary 4.5]{BMP-2021}. 
Then Theorem~\ref{thm:principle} and Proposition~\ref{prop:principal-klt} give an exact tensor equivalence
$$\varphi^* : \NF(J_A^{\bar\delta}(C)) \xrightarrow{\sim} \NF(M_G^\delta(C)).$$
Thus we obtain the following result.  

\begin{theorem}\label{thm:principal-bundles}
	With the above notation, the morphism $\varphi$ induces an isomorphism of $S$--fundamental group-schemes 
	$$\varphi_*^S : \pi_1^S(M_G^\delta(C), [E]) \longrightarrow \pi_1^S(J_A^{\bar\delta}(C), \varphi([E])),$$ 
	for every closed point $[E] \in M_G^\delta(C)$. 
\end{theorem}

For $G = \op{GL}_n(\bb C)$, we give an independent proof. 

\begin{corollary}
	\label{cor:curve-bundle-moduli}
	Assume that $g \ge 2$. 
	Let $U_C(n,d)$ be the projective moduli space of semistable vector bundles of rank $n\geq1$ and degree $d$, and let
	\[
	\det:U_C(n,d)\longrightarrow\Pic^d(C)
	\]
	be the determinant morphism. Then pullback by $\det$ induces an exact tensor equivalence
	\[
	{\det}^*:\NF(\Pic^d(C))\xrightarrow{\sim}\NF(U_C(n,d)).
	\]
	For a closed point $[E] \in U_C(n,d)$, it also induces an isomorphism
	\[
	\ps(U_C(n,d), [E])\xrightarrow{\sim}
	\ps(\Pic^d(C),\det(E)).
	\]
\end{corollary}

\begin{proof}
	By Proposition~\ref{prop:principal-klt}, $U_C(n,d)$ is of klt type. The variety $\Pic^d(C)$ is smooth and projective. We verify the topological hypothesis of Theorem~\ref{thm:principle} independently in this case.
	
	Fix $\Lambda\in\Pic^d(C)$ and write $J=\Pic^0(C)$. Tensor product gives an isomorphism
	\[
	U_C(n,\Lambda)\times J
	\xrightarrow{\sim}
	U_C(n,d)\times_{\Pic^d(C)}J,
	\]
	where $U_C(n,\Lambda)=\det^{-1}(\Lambda)$ and $J\to\Pic^d(C)$ sends $L$ to $\Lambda\otimes L^{\otimes n}$. This last map is a finite \'{e}tale cover. Thus the determinant map is a locally trivial topological fibration with fiber $U_C(n,\Lambda)$.
	
	The fiber is a normal projective variety, and it is unirational by \cite[Theorem 1]{HeinUnirational}; see also \cite[Section 7]{BLS}. A smooth projective resolution of it is unirational, hence rationally connected and simply connected \cite[Theorem 3.5]{CampanaTwistor}. A resolution of a normal projective variety induces a surjection on topological fundamental groups \cite[Remark 1.2]{CampanaTwistor}. The fiber is therefore simply connected. The homotopy sequence of the determinant fibration shows that $\det_*$ is an isomorphism on topological fundamental groups. The result follows from Theorem~\ref{thm:principle}.
\end{proof}

\end{document}